\documentclass[a4 paper,12pt,bezier]{article}
\usepackage[top=3cm,bottom=3cm,left=2.5cm,right=2.5cm]{geometry}
\usepackage{amsmath}
\usepackage{amsfonts,amsthm,amssymb}
\usepackage{mathrsfs}
\usepackage{amsfonts}
\usepackage{graphics,subfigure,caption2}
\usepackage{tikz, color}
\usepackage[colorlinks=true,anchorcolor=blue,filecolor=blue,linkcolor=blue,urlcolor=blue,citecolor=blue]{hyperref}
\usepackage{graphics,epstopdf}
\usepackage{latexsym,bm}
\usepackage{amsfonts,amsthm,amssymb,mathrsfs,bbding}
\usepackage [latin1]{inputenc}
\usepackage{titlesec}
\usepackage[titletoc]{appendix}
\usepackage{indentfirst}
\usepackage{listings}
\usepackage{float}
\newtheorem{thm}{Theorem}[section]
\newtheorem{conj}{Conjecture}[section]

\newtheorem{lem}{Lemma}[section]
\newtheorem{false statement}{False statement}[section]

\theoremstyle{definition}

\begin{document}

\title{Edge-connectivity keeping edges and trees in $k$-edge-connected graphs
\footnote{Supported by Natural Science Foundation of Xinjiang Uygur Autonomous Region (2025D01E02) and National Natural Science Foundation of China (12261086).}}
\author{{Zhaolin Teng},  {Yingzhi Tian}\thanks{Corresponding author. E-mail: zlteng03@163.com (Z. Teng), tianyzhxj@163.com (Y. Tian).}\\
{\footnotesize College of Mathematics and System Science, Xinjiang University, Urumqi, Xinjiang, 830046, PR China}}
\date{}

\maketitle {\flushleft\large\bf Abstract:}
Mader [J. Comb. Theory Ser. B 40 (1986) 152-158] proved that every $k$-edge-connected graph $G$ with minimum degree at least $k+1$ contains a vertex $u$ such that $G-\{u\}$ is still $k$-edge-connected. 
In this paper, we prove that every $k$-edge-connected graph $G$ with minimum degree at least $ k+2$ contains an edge $uv$ such that $G-\{u,v\}$ remains $k$-edge-connected. 
In addition, we show that for any tree $T$ of order $m$, every $k$-edge-connected graph $G$ with minimum degree at least $ \lfloor 4k/3\rfloor +2m-2$ contains a subtree $T'$ isomorphic to $T$ such that $G-V(T')$ remains $k$-edge-connected.

\vspace{0.1cm}
\begin{flushleft}
\end{flushleft}

\section{Introduction}

Throughout this paper, all graphs considered are finite and simple. For graph theoretical terminologies and notation not defined here, we follow \cite{Bondy}. 
For a graph $G$, let $V(G)$ and $E(G)$ denote its \emph{vertex set} and \emph{edge set}, respectively. 
The \emph{order} of $G$, denoted by $|V(G)|$, is the number of its vertices.
For a nonempty vertex subset $S$ of a graph $G$, denote by $G[S]$ the subgraph induced by $S$ and $G-S=G[V(G)\setminus S]$.
We use $\delta(G)$, $\kappa(G)$ and $\lambda(G)$ to denote the \emph{minimum degree}, the \emph{connectivity} and the \emph{edge-connectivity} of $G$.
For a positive integer $k$, a graph $G$ is said to be \emph{$k$-connected} (respectively, \emph{$k$-edge-connected}) if $\kappa(G)\geq k$ (respectively, $\lambda(G)\geq k$). 
As in \cite{Hasunuma4}, $K_1$ is regarded as connected and $1$-edge-connected, but not $k$-connected for $k\ge 2$.

Finding substructures whose removal preserves the connectivity is a classical problem. In 1972, Chartrand, Kaigars and Lick proved the following fundamental result.

\begin{thm}(\cite{Chartrand})
    Every $k$-connected graph $G$ of minimum degree $\delta(G)\geq \lfloor \frac{3k}{2}\rfloor$ has a vertex $u$ such that $\kappa(G-\{u\})\ge k$.
\end{thm}

In 2008, Fujita and Kawarabayashi in \cite{Fujita} extended this type of question to the deletion of two adjacent vertices. Subsequently, Mader \cite{Mader} proved that the deleted subgraph could be a path.

\begin{thm}(\cite{Mader})\label{Mth}
    Every $k$-connected graph $G$ with $\delta(G)\geq \lfloor \frac{3k}{2} \rfloor +m-1$ contains a path $P$ of order $m$ such that $\kappa(G-V(P))\ge k$.
\end{thm}

Mader further conjectured that a path could be replaced by an arbitrary prescribed tree $T$ of order $m$.

\begin{conj}\label{conj2}(\cite{Mader})
    For any tree $T$ of order $m$, every $k$-connected graph $G$ with $\delta(G)\geq \lfloor \frac{3k}{2} \rfloor +m-1$ contains a tree $T'\cong T$ such that $\kappa(G-V(T'))\geq k$.
\end{conj}

Actually, the main result in \cite{Diwan} implies that conjecture \ref{conj2} holds for $k=1$. For $k=2$, many researchers made contributions to solve Conjecture \ref{conj2}, see \cite{Hasunuma1,Hasunuma3,Hong, Lu, Tian, Tian2}. In 2022, Hong and Liu \cite{Hong1} confirmed Conjecture \ref{conj2} for $k=2$ and $k=3$. As far as we know, Conjecture \ref{conj2} remains open for $k\geq 4$. However, Liu, Ying and Hong \cite{Liu} showed that Conjecture~\ref{conj2} holds if $\delta(G)\ge 3k+4m-6$. Hasunuma \cite{Hasunuma4} showed that Conjecture~\ref{conj2} is true for the class of $k$-connected cographs, which is known to be equivalent to the class of $P_4$-free graph.

A parallel question asks for the deletion of the vertices of a tree while preserving edge-connectivity.
For a single vertex, Mader's work in \cite{Mader2} on critically edge-connected graphs yields the following assertion.

\begin{thm}(\cite{Mader2})
    Every $k$-edge-connected graph $G$ with $\delta(G)\ge k+1$ contains a vertex $u$ such that $\lambda(G-\{u\})\ge k$.
\end{thm}

This naturally leads to the following problem: for any tree $T$ of order $m$, how large must $\delta(G)$ be in order to contain a tree $T'\cong T$ such that $\lambda(G-V(T'))\ge k$?
Hasunuma's work in \cite{Hasunuma4} proposed the following conjecture, which was proved to be true for $k$-edge-connected cographs. For a true-or-false statement $P$, Iverson's convention $[P]$ is defined to be $1$ (respectively, $0$) if $P$ is true (respectively, false).

\begin{conj}(\cite{Hasunuma4})\label{conj1.2}
    For any tree $T$ of order $m$, every $k$-edge-connected graph $G$ with $\delta(G)\ge k+m-[k=1]$ contains a subtree $T'\cong T$ such that $G-V(T')$ is $k$-edge-connected.
\end{conj}

Since the definitions of $1$-edge-connected graph and $1$-connected graph are equivalent, Diwan and Tholiya's work in \cite{Diwan} also yields that conjecture \ref{conj1.2} holds for $k=1$.
Motivated by these results, we investigate the problems of deleting the vertices of an edge and a prescribed tree while preserving $k$-edge-connectivity. 
Unlike the deletion edges, vertex deletion removes all incident edges, which makes the preservation of edge-connectivity considerably more challenging. 
We verify Conjecture~\ref{conj1.2} for $m=2$, and prove that for any tree of order $m$, it is enough to assume $\delta(G)\ge \lfloor \frac{4k}{3}\rfloor +2m-2$. 
More precisely, we prove the following two theorems.

\begin{thm}\label{mainthm1}
    Let $k\ge 1$. Every $k$-edge-connected graph $G$ with $\delta(G)\ge k+2-[k=1]$ contains an edge $uv$ such that $G-\{u,v\}$ is $k$-edge-connected.
\end{thm}

\begin{thm}\label{mainthm}
Let $k,m \ge 2$. For any tree $T$ of order $m$, every $k$-edge-connected graph $G$ with $\delta(G)\ge \lfloor \frac{4k}{3}\rfloor +2m-2$ contains a subtree $T'\cong T$ such that $G-V(T')$ is $k$-edge-connected.
\end{thm}

The remainder of this paper is organized as follows. 
We prove Theorem~\ref{mainthm1} in Section~\ref{sec2}. Section~\ref{sec3} is devoted to the proof of Theorem~\ref{mainthm}. Concluding remarks are given in Section~\ref{sec4}.

\vspace*{2mm}

\section{Removable edges}\label{sec2}

In this section we prove Theorem~\ref{mainthm1} through a strengthened result for induced subgraphs.
We use the following notation. For two disjoint vertex sets $X,Y\subseteq V(G)$, let $d_G(X,Y)$ denote the number of edges joining $X$ and $Y$. For $x\in V(G)$ and $U\subseteq V(G)$, write $d_G(U)=d_G(U,V(G)\setminus U)$ and $d_G(x,U)=|N_G(x)\cap U|$.

\begin{thm}\label{mainthm2}
    Let $H$ be an induced subgraph of a graph $G$, and $h$ be a positive integer with $h\ge 1$. Set 
    $$
    D=V(G)\setminus V(H), \quad \alpha =\lfloor \frac{d_G(V(H),D)}{2}\rfloor, \quad I=\{v\in V(H): d_G(v,D)=0\}.
    $$
    Suppose that $H$ is $h$-edge-connected, $E(H[I])\neq \emptyset$ and $d_G(v)\ge h+\alpha +2$ for any $v\in V(H)$. Then there exists an edge $xy\in E(H[I])$ such that $\lambda(H-\{x,y\})\ge h$.
\end{thm}

\begin{proof}
Suppose, to the contrary, that $\lambda(H-\{x,y\})<h$ for any $xy\in E(H[I])$. Among all counterexamples, choose a counterexample $G$ of minimum order. 
For an edge $xy\in E(H[I])$, consider a set $S\subseteq\{x,y\}$ with minimum cardinality such that $\lambda(H-S)<h$. 
Let $(A,B)$ be a partition of $V(H)\setminus S$ satisfying $A,B \neq \emptyset$, $d_H(A,B)=\lambda(H-S)$.
Indeed, $S\subseteq I$ implies $d_G(S,D)=0$. Hence, $d_G(A,D)+d_G(B,D)=d_G(V(H),D)$, and $d_G(A,D)\le \alpha$ or $d_G(B,D)\le \alpha$, say $d_G(A,D)\le \alpha$.
Among all such sets $S$ and $A$, choose a pair $(S,A)$ minimizing $|S|+|A|$. 
For our choice, set $B=V(H)\setminus (A\cup S)$, $s=|S|\in \{1,2\}$ and $t=d_H(A,B)=\lambda(H-S)\le h-1$.

Let $Y=\{v\in A: d_G(v,B\cup D)=0\}$. We first show that $E(H[Y])\ne \emptyset$. We assert $|A|\ge h+\alpha +3-s$. If $1 \le |A|\le h+\alpha +2-s$, then for any $v\in A$, $d_G(v,B\cup D)\ge d_G(v)-(|A|-1)-s\ge h+\alpha +3-s-|A|$. Counting all neighbors outside $A$ gives 
$$
t+d_G(A,D)\ge |A|(h+\alpha+3-s-|A|)\ge h+\alpha +2-s\ge h+\alpha,
$$
whereas $t+d_G(A,D)\le h-1+\alpha$, a contradiction. Thus $|A|\ge h+\alpha+3-s$.
By the definition of $Y$, we have $|A\setminus Y|\le d_G(A,B\cup D)\le t+\alpha$. Therefore,
$$
|Y|\ge h+\alpha +3-s-(t+\alpha)=h+3-s-t\ge 4-s\ge 2.
$$
Moreover, for any $v\in Y$,
$$
d_{H[Y]}(v)\ge d_G(v)-s-|A\setminus Y|\ge h+\alpha +2-s-(t+\alpha)=h+2-s-t\ge 3-s\ge 1,
$$
that is, $\delta(H[Y])\ge 1$. Thus $E(H[Y])\neq \emptyset$.

\vspace{0.1cm}
\begin{center}
\tikzset{every picture/.style={line width=0.75pt}} 

\begin{tikzpicture}[x=0.75pt,y=0.75pt,yscale=-1,xscale=1]

\draw   (363,81) -- (415,81) -- (415,196) -- (363,196) -- cycle ;
\draw   (241,81) -- (293,81) -- (293,196) -- (241,196) -- cycle ;
\draw    (327,101) -- (327,178) ;
\draw [shift={(327,178)}, rotate = 90] [color={rgb, 255:red, 0; green, 0; blue, 0 }  ][fill={rgb, 255:red, 0; green, 0; blue, 0 }  ][line width=0.75]      (0, 0) circle [x radius= 3.35, y radius= 3.35]   ;
\draw [shift={(327,101)}, rotate = 90] [color={rgb, 255:red, 0; green, 0; blue, 0 }  ][fill={rgb, 255:red, 0; green, 0; blue, 0 }  ][line width=0.75]      (0, 0) circle [x radius= 3.35, y radius= 3.35]   ;
\draw  [dash pattern={on 4.5pt off 4.5pt}]  (201,139.5) -- (453,139.5) ;

\draw (250,61.4) node [anchor=north west][inner sep=0.75pt]  [font=\small]  {$A\setminus R$};
\draw (383,61.4) node [anchor=north west][inner sep=0.75pt]  [font=\small]  {$B$};
\draw (215,113.4) node [anchor=north west][inner sep=0.75pt]  [font=\small]  {$C_{1}$};
\draw (215,152.4) node [anchor=north west][inner sep=0.75pt]  [font=\small]  {$C_{2}$};
\draw (262,102.4) node [anchor=north west][inner sep=0.75pt]  [font=\small]  {$P$};
\draw (262,158.4) node [anchor=north west][inner sep=0.75pt]  [font=\small]  {$Q$};
\draw (383,102.4) node [anchor=north west][inner sep=0.75pt]  [font=\small]  {$B_{1}$};
\draw (383,159.4) node [anchor=north west][inner sep=0.75pt]  [font=\small]  {$B_{2}$};
\draw (336,94.4) node [anchor=north west][inner sep=0.75pt]  [font=\small]  {$a$};
\draw (334,166.4) node [anchor=north west][inner sep=0.75pt]  [font=\small]  {$b$};
\draw (321,61.4) node [anchor=north west][inner sep=0.75pt]  [font=\small]  {$S$};
\draw (186,220) node [anchor=north west][inner sep=0.75pt]  [font=\small] [align=left] {Figure 1: Illustration for the proof of Theorem 2.1.};

\end{tikzpicture}
\end{center}

\vspace{0.1cm}
\noindent \textbf{Claim 1.}
    $t\ge 4$ and $\lambda(H[A]-\{u,v\})\le \lfloor\frac{t}{2}\rfloor -2$ for any $uv\in E(H[Y])$.

\vspace{0.1cm}
\noindent \textbf{Proof of Claim 1.} Take an arbitrary edge $uv\in E(H[Y])$. Choose a subset $R\subseteq\{u,v\}$ with minimum cardinality such that $g=\lambda(H-R)<h$. 
Let $(C_1,C_2)$ be a partition of $V(H)\setminus R$ satisfying $C_1,C_2\ne \emptyset$ and $d_H(C_1,C_2)=\lambda(H-R)$. Set 
$$
P=A\cap C_1, \quad Q=A\cap C_2, \quad B_1=B\cap C_1, \quad B_2=B\cap C_2,
$$
as illustrated in Figure 1. Since $R\subseteq Y$, $d_G(R,B\cup D)=0$.

We first show that $S\cap C_1\neq \emptyset$ and $S\cap C_2 \neq \emptyset$. Otherwise, without loss of generality, suppose $S\subseteq C_2$. Then $C_1=P\cup B_1$ and $C_2=Q\cup S \cup B_2$. If $P=\emptyset$, then $C_1\subseteq B$. As $d_H(R,B)=0$, we have $g=d_{H-R}(C_1)=d_H(C_1)\ge h$, a contradiction. Thus $P\neq \emptyset$. If $B_2=\emptyset$, then $C_2=Q\cup S$ and 
$$
|C_2|+|R|=|Q|+|S|+|R|=|A|-|P|+|S|<|A|+|S|.
$$
As $S\subseteq I$, $d_G(C_2,D)\le d_G(A,D)\le \alpha$, so $(R,C_2)$ contradicts the choice of $(S,A)$. If $B_2\neq \emptyset$, by $t=\lambda(H-S)$ and $g=\lambda(H-R)$, we have
\begin{equation}\label{equ1}
\begin{aligned}
    t&=d_H(A,B)\\
    &=d_H(P,B_1)+d_H(P,B_2)+d_H(Q,B_1) +d_H(Q,B_2)+d_H(R,B_1)+d_H(R,B_2)
\end{aligned}
\end{equation}
and
\begin{equation}\label{equ2}
\begin{aligned}
    g&=d_H(C_1,C_2)\\
    &=d_H(P,Q)+d_H(P,S)+d_H(P,B_2)+d_H(B_1,Q)+d_H(B_1,S)+d_H(B_1,B_2).
\end{aligned}
\end{equation}
Moreover, by directly counting the edges outside $P$ and $B_2$, we obtain
\begin{equation}\label{equ3}
    d_{H-R}(P)=d_H(P,Q)+d_H(P,S)+d_H(P,B_1)+d_H(P,B_2)
\end{equation}
and
\begin{equation}\label{equ4}
    d_{H-S}(B_2)=d_H(B_2,P)+d_H(B_2,Q)+d_H(B_2,R)+d_H(B_2,B_1).
\end{equation}
Note that $d_H(R,B)=0$. By (\ref{equ1})$+$(\ref{equ2})$-$(\ref{equ3})$-$(\ref{equ4}), we have
$$
t+g-d_{H-R}(P)-d_{H-S}(B_2)=2d_H(Q,B_1)+d_H(B_1,S)\ge 0.
$$
As $P\subsetneq H-R$ and $B_2\subsetneq H-S$, we get $d_{H-R}(P)\ge g$ and $d_{H-S}(B_2)\ge t$. So,
$$
t+g\ge d_{H-R}(P)+d_{H-S}(B_2)\ge g+t.
$$
Consequently, $d_{H-R}(P)=g$. We also have $d_G(P,D)\le d_G(A,D)\le \alpha$. However,
$$
|R|+|P|\le |A|<|A|+|S|,
$$ 
again a contradiction to the minimality of $|S|+|A|$. Thus, $S\cap C_1\neq \emptyset$ and $S\cap C_2 \neq \emptyset$. Since $|S|\le 2$, we obtain $|S|=2$. Let $S=\{a,b\}$ and $ab\in E(H)$. Without loss of generality, assume that $a\in C_1$ and $b\in C_2$. The assumption of $S$ implies $\lambda(H-\{a\})\ge h$ and $\lambda(H-\{b\})\ge h$.

Next, we show $B_1, B_2\neq \emptyset$. If $B_1=\emptyset$, then $C_1=P\cup \{a\}$, and
$$
|C_1|+|R|=|P|+|R|+1\le |A|+1<|A|+|S|.
$$
Also $d_G(C_1,D)=d_G(P,D)\le \alpha$ because $a\in I$. This is also a contradiction. Symmetrically, we obtain $B_2\neq \emptyset$. 

Since $\lambda(H-\{a\})\ge h$, we get $d_{H-\{a\}}(B_1)\ge h$. As $d_H(R,B)=0$, we have
$$
d_{H-\{a\}}(B_1)=d_H(B_1,P)+d_H(B_1,Q)+d_H(B_1,B_2)+d_H(B_1,b).
$$
On the other hand, we have 
$$
g\ge d_H(B_1,Q)+d_H(B_1,B_2)+d_H(B_1,b)+d_H(P,Q)+1.
$$
Thus,
$$
h-1\ge g\ge d_{H-\{a\}}(B_1)-d_H(B_1,P)+d_H(P,Q)+1\ge h-d_H(B_1,P)+d_H(P,Q)+1,
$$
and hence $d_H(B_1,P)\ge d_H(P,Q)+2$.
Symmetrically, $d_H(B_2,Q)\ge d_H(P,Q)+2$.  
It follows that 
$$
t\ge d_H(B_1,P)+d_H(B_2,Q)\ge 2 d_H(P,Q)+4.
$$
Therefore, $t\ge 4$ and $d_H(P,Q)\le \lfloor\frac{t}{2}\rfloor-2$.
Since $u,v\in Y$, neither $u$ nor $v$ is adjacent to $B$. However, we get $d_H(B_1,P)>0$ and $d_H(B_2,Q)>0$, so $P\setminus \{u,v\}\neq \emptyset$ and $Q\setminus \{u,v\}\neq \emptyset$. Therefore, 
$$
\lambda(H[A]-\{u,v\})\le d_H(P\setminus \{u,v\}, Q\setminus \{u,v\})\le d_H(P,Q)\le \lfloor\frac{t}{2}\rfloor-2.
$$
As $uv$ is arbitrary, the claim holds.

For any nonempty subset $K\subsetneq A$, since $\lambda(H-S)=t$, we have $d_{H-S}(K)\ge t$ and $d_{H-S}(A\setminus K)\ge t$. Thus, 
$$
d_{H-S}(K)+d_{H-S}(A\setminus K)=2d_H(K,A\setminus K)+t\ge 2t.
$$
Hence, $d_H(K, A \setminus K)\ge \lceil \frac{t}{2}\rceil $. Since $K$ is arbitrary, $\lambda(H[A])\ge \lceil \frac{t}{2}\rceil $. 

Define $h'=\lfloor \frac{t}{2}\rfloor-1$, $H'=H[A]$ and $G'=G-S$. As $4\le t\le h-1$, we have $h'\ge 1$. Since $H$ is an induced subgraph of $G$, $H'$ is an induced subgraph of $G'$. Moreover, $\lambda(H')\ge \lceil \frac{t}{2}\rceil\ge  h'$. 
Set $D'=V(G')\setminus V(H')=B\cup D$ and $\alpha'=\lfloor \frac{d_{G'}(V(H'),D')}{2}\rfloor$. Since 
$$
d_{G'}(A,D')=d_G(A,B)+d_G(A,D)=t+d_G(A,D)\le t+\alpha,
$$
we obtain $\alpha'\le \lfloor\frac{t+\alpha}{2}\rfloor$. For any $w\in V(H')$, we have $d_{G'}(w)\ge d_G(w)-2\ge h+\alpha$. Moreover,
$$
h'+\alpha'+2\le \lfloor\frac{t}{2}\rfloor-1+\lfloor\frac{t+\alpha}{2}\rfloor+2\le t+\lfloor\frac{\alpha}{2}\rfloor+1\le h+\alpha.
$$
It follows that $d_{G'}(w)\ge h'+\alpha'+2$ for every $w\in V(H')$. Finally, let $I'=\{w\in V(H'): d_{G'}(w,D')=0\}$. Since $D'=B\cup D$, we have $I'=Y$, and hence $E(H'[I'])=E(H[Y])\neq \emptyset$. However, by Claim 1, $\lambda(H'-\{u,v\})\le \lfloor\frac{t}{2}\rfloor-2=h'-1<h'$ for every $uv\in E(H'[I'])$. Thus, $G'$ is another counterexample to the theorem. Since $S\ne \emptyset$, $|V(G')|=|V(G)|-|S|<|V(G)|$, contradicting the minimality of $|V(G)|$. This completes the proof.

\end{proof}

We now give the proof of Theorem~\ref{mainthm1}.

\begin{proof}[Proof of Theorem~\ref{mainthm1}]
For $k=1$, the theorem follows from Theorem~\ref{Mth}, applied with $m=2$.
Suppose $k\ge 2$. The theorem follows from Theorem~\ref{mainthm2} by choosing $H=G$ and $h=k$. Then $D=\emptyset$, $\alpha=0$ and $I=V(G)$. The degree condition $\delta(G)\ge k+2$ gives an edge $uv\in E(G)$ such that $\lambda(G-\{u,v\})\ge k$.

\end{proof}

\section{Removable trees}\label{sec3}

In this section, we first prove an auxiliary lemma on edge-disjoint paths and then apply it to the proof of our main theorem. An $(x,y)$-path is a path with endvertices $x$ and $y$. For a path $P$ and two vertices $u,v\in V(P)$, denote by $P[u,v]$ the subpath of $P$ with endvertices $u$ and $v$. For two sets $A$ and $B$, we use $A\mathbin{\dot\cup} B$ to denote the disjoint union of $A$ and $B$.

\begin{lem}\label{lem1}
    Suppose that $V(G)=A\mathbin{\dot\cup} B \mathbin{\dot\cup} S$, where $A,B\ne \emptyset$ and $t=d_G(A,B)=\lambda(G-S)\ge 2$. For $1\le i\le t$, let $x_iy_i$ be the edges between $A$ and $B$, where $x_i\in A, y_i\in B$. Let $X=\{x\in A: d_G(x,B)>0\}$ and $Y=A\setminus X$. If $Y\ne \emptyset$, then there exist a vertex $z\in Y$ and $t$ pairwise edge-disjoint $(z,x_i)$-paths $P_i$ in $G[A]$ such that, with $\Gamma =\bigcup _{i=1}^tV(P_i)$, 
    $X\subseteq \Gamma$,  $d_G(z,\Gamma )= t$, and $d_G(v,\Gamma)\le \lfloor\frac{4t+1}{3}\rfloor$ for every $v\in A\setminus \Gamma$.
    
\end{lem}

\begin{proof}
    Since $\lambda(G-S)=t$, by Menger's theorem, for any $z\in Y$ and $b\in B$, there are $t$ pairwise edge-disjoint $(z,b)$-paths in $G-S$. Each of them crosses from $A$ to $B$ at least once, while exactly $t$ edges join $A$ and $B$. Hence, every path use exactly one such edge, and all cut edges are used. The subpaths in $G[A]$ therefore give edge-disjoint $(z,x_i)$-paths $P_1,\ldots,P_t$. This is possible for every $z\in Y$ and the terminal vertices $x_i$ are not necessarily distinct. 
    Among all such choices of the common initial vertex $z\in Y$ and the corresponding families of $t$ pairwise edge-disjoint paths, choose one minimizing the total length $\ell =\sum _{i=1}^t|E(P_i)|$, and subject to this choice, minimize $|\Gamma|=|\bigcup _{i=1}^tV(P_i)|$. 
    Clearly, $X\subseteq \Gamma $.  
    Since these $t$ paths are pairwise edge-disjoint and have the common initial vertex $z$, their initial edges are distinct, implying $d_G(z,\Gamma)\ge t$. On the other hand, if $u\in V(P_i)$ and $zu\notin E(P_i) $, then replacing the subpath $P_i[z,u]$ of $P_i$ by $zu$ strictly decreases the total length $\ell$, a contradiction. Thus, every edge joining $z$ to $\Gamma$ belongs to the paths. Since each path contains exactly one edge incident with $z$, we have $d_G(z,\Gamma)\le t$. Hence, we conclude that $d_G(z,\Gamma)=t$.

    Let $v\in A\setminus \Gamma$. If $P_i$ contains two neighbors of $v$, say $p$ and $q$, such that $|E(P_i[p,q])|\ge 3$, then replacing $P_i[p,q]$ by $pvq$ strictly decreases $\ell$. Thus, every $P_i$ contains at most three neighbors of $v$, and if there are exactly three, they occur consecutively in $P_i$. 
    Let $N=N_G(v)\cap (\Gamma \setminus \{z\})$. 
    Assign each vertex of $N$ to exactly one path containing it, and let $N_i$ be the set of vertices assigned to $P_i$.
    Thus, $N$ can be denoted as a disjoint union $N=N_1 \mathbin{\dot\cup}\cdots\mathbin{\dot\cup}N_t$, where $N_i \subseteq V(P_i)$ for each $1\le i\le t$. Note that $N_i=\emptyset$ is allowed. Clearly, $|N_i|\le 3$ for each $i$. Choose such an assignment minimizing $n_3:=|\{i: |N_i|=3\}|$.
    We claim that $n_3\le 1$. If $vz\in E(G)$, then $z$ is a neighbor of $v$ on every $P_i$, so $|N_i|\le 2$ and hence $n_3=0$. Thus, assume $vz\notin E(G)$ and, to the contrary, $n_3\ge 2$. 
    Choose a path $P_{i_0}$ with $|N_{i_0}|=3$, and let $\mathcal{P}$ be the smallest family containing $P_{i_0}$ such that whenever $P_i\in \mathcal{P}$ and $N_i\cap V(P_j)\ne \emptyset$, we have $P_j\in \mathcal{P}$. Set $a=|\mathcal{P}|$ and $U=\bigcup_{P_i\in \mathcal{P}}N_i$. By the minimality of $n_3$, every path in $\mathcal{P}$ has at least two assigned vertices. Otherwise, there is a shortest sequence $P_{i_0}, \ldots, P_{i_r}$ such that $|N_{i_r}|\le 1$ and $N_{i_{j-1}}\cap V(P_{i_j})\ne \emptyset$ for $1\le j\le r$. Changing the assignment of one vertex in each intersection from $P_{i_{j-1}}$ to $P_{i_j}$ decreases $n_3$, a contradiction. 
    On the one hand, the initial path has three assigned vertices, and each of the other $a-1$ paths has at least two. On the other hand, each path contains at most three neighbors of $v$, and every newly added path shares at least one such neighbor with a previously selected path. Thus, each additional path contributes at most two new neighbors.
    Consequently,
    $$
    2a+1\le |U|\le |N\cap \bigcup_{P_i\in \mathcal{P}}V(P_i)|\le 3+2(a-1)=2a+1.
    $$
    The equality implies that $\mathcal{P}$ contains exactly one path with three assigned vertices and that every path in $\mathcal{P}$ contains exactly three consecutive neighbors of $v$, all belonging to $U$. 
    These neighbors form a subpath of length two on each path.
    Since the resulting $a$ subpaths have at most $2a$ distinct endvertices, while $|U|=2a+1$, there exists $u\in U$ that is an internal vertex of every such subpath containing it. Moreover, no path outside $\mathcal{P}$ contains $u$.
    Since $n_3\ge 2$, the same argument yields another family $\mathcal{P}'$ and a vertex $w$ with the same property as $u$. We know that $\mathcal{P}$ and $\mathcal{P}'$ are disjoint, since no path in $\mathcal{P}$ contains a neighbor assigned outside $\mathcal{P}$. 
    On every path containing $u$ or $w$, replace the two edges incident with that vertex by the corresponding edges through $v$. 
    We can obtain that these replacements preserve the terminal vertices, total length and pairwise edge-disjointness of the paths. 
    Let $\Gamma'$ be the union of the vertex sets of the resulting paths.
    As both $u$ and $w$ are removed, while at most $v$ is added, we have $|\Gamma'|\le |\Gamma|-1$, contrary to the minimality of $|\Gamma|$.
    Therefore $n_3\le 1$. 

    For $0\le j\le 3$, write $n_j=|\{i: |N_i|=j\}|$. We have
    $$
    t=n_0+n_1+n_2+n_3, \quad |N|=n_1+2n_2+3n_3, \quad n_3\le 1.
    $$

\vspace{0.1cm}

\begin{center}
\tikzset{every picture/.style={line width=0.75pt}} 

\begin{tikzpicture}[x=0.75pt,y=0.75pt,yscale=-1,xscale=1]

\draw    (161,97) -- (178,130) ;
\draw [shift={(161,97)}, rotate = 62.74] [color={rgb, 255:red, 0; green, 0; blue, 0 }  ][fill={rgb, 255:red, 0; green, 0; blue, 0 }  ][line width=0.75]      (0, 0) circle [x radius= 3.02, y radius= 3.02]   ;
\draw    (178,130) -- (210,130) ;
\draw [shift={(210,130)}, rotate = 0] [color={rgb, 255:red, 0; green, 0; blue, 0 }  ][fill={rgb, 255:red, 0; green, 0; blue, 0 }  ][line width=0.75]      (0, 0) circle [x radius= 3.02, y radius= 3.02]   ;
\draw  [dash pattern={on 0.84pt off 2.51pt}]  (448,129) -- (485,129) ;
\draw [shift={(485,129)}, rotate = 0] [color={rgb, 255:red, 0; green, 0; blue, 0 }  ][fill={rgb, 255:red, 0; green, 0; blue, 0 }  ][line width=0.75]      (0, 0) circle [x radius= 3.02, y radius= 3.02]   ;
\draw [shift={(448,129)}, rotate = 0] [color={rgb, 255:red, 0; green, 0; blue, 0 }  ][fill={rgb, 255:red, 0; green, 0; blue, 0 }  ][line width=0.75]      (0, 0) circle [x radius= 3.02, y radius= 3.02]   ;
\draw    (465,95) -- (485,129) ;
\draw [shift={(465,95)}, rotate = 59.53] [color={rgb, 255:red, 0; green, 0; blue, 0 }  ][fill={rgb, 255:red, 0; green, 0; blue, 0 }  ][line width=0.75]      (0, 0) circle [x radius= 3.02, y radius= 3.02]   ;
\draw    (358,129) -- (389,129) ;
\draw [shift={(389,129)}, rotate = 0] [color={rgb, 255:red, 0; green, 0; blue, 0 }  ][fill={rgb, 255:red, 0; green, 0; blue, 0 }  ][line width=0.75]      (0, 0) circle [x radius= 3.02, y radius= 3.02]   ;
\draw    (465,95) -- (448,129) ;
\draw [shift={(465,95)}, rotate = 116.57] [color={rgb, 255:red, 0; green, 0; blue, 0 }  ][fill={rgb, 255:red, 0; green, 0; blue, 0 }  ][line width=0.75]      (0, 0) circle [x radius= 3.02, y radius= 3.02]   ;
\draw  [dash pattern={on 0.84pt off 2.51pt}]  (210,130) -- (242,130) ;
\draw [shift={(242,130)}, rotate = 0] [color={rgb, 255:red, 0; green, 0; blue, 0 }  ][fill={rgb, 255:red, 0; green, 0; blue, 0 }  ][line width=0.75]      (0, 0) circle [x radius= 3.02, y radius= 3.02]   ;
\draw    (242,130) -- (274,130) ;
\draw [shift={(274,130)}, rotate = 0] [color={rgb, 255:red, 0; green, 0; blue, 0 }  ][fill={rgb, 255:red, 0; green, 0; blue, 0 }  ][line width=0.75]      (0, 0) circle [x radius= 3.02, y radius= 3.02]   ;
\draw    (146,130) -- (178,130) ;
\draw [shift={(178,130)}, rotate = 0] [color={rgb, 255:red, 0; green, 0; blue, 0 }  ][fill={rgb, 255:red, 0; green, 0; blue, 0 }  ][line width=0.75]      (0, 0) circle [x radius= 3.02, y radius= 3.02]   ;
\draw  [dash pattern={on 0.84pt off 2.51pt}]  (114,130) -- (146,130) ;
\draw [shift={(146,130)}, rotate = 0] [color={rgb, 255:red, 0; green, 0; blue, 0 }  ][fill={rgb, 255:red, 0; green, 0; blue, 0 }  ][line width=0.75]      (0, 0) circle [x radius= 3.02, y radius= 3.02]   ;
\draw    (82,130) -- (114,130) ;
\draw [shift={(114,130)}, rotate = 0] [color={rgb, 255:red, 0; green, 0; blue, 0 }  ][fill={rgb, 255:red, 0; green, 0; blue, 0 }  ][line width=0.75]      (0, 0) circle [x radius= 3.02, y radius= 3.02]   ;
\draw [shift={(82,130)}, rotate = 0] [color={rgb, 255:red, 0; green, 0; blue, 0 }  ][fill={rgb, 255:red, 0; green, 0; blue, 0 }  ][line width=0.75]      (0, 0) circle [x radius= 3.02, y radius= 3.02]   ;
\draw    (358,129) -- (386,145) ;
\draw [shift={(386,145)}, rotate = 29.74] [color={rgb, 255:red, 0; green, 0; blue, 0 }  ][fill={rgb, 255:red, 0; green, 0; blue, 0 }  ][line width=0.75]      (0, 0) circle [x radius= 3.02, y radius= 3.02]   ;
\draw [shift={(358,129)}, rotate = 29.74] [color={rgb, 255:red, 0; green, 0; blue, 0 }  ][fill={rgb, 255:red, 0; green, 0; blue, 0 }  ][line width=0.75]      (0, 0) circle [x radius= 3.02, y radius= 3.02]   ;
\draw  [dash pattern={on 0.84pt off 2.51pt}]  (386,145) -- (415,161) ;
\draw [shift={(415,161)}, rotate = 28.89] [color={rgb, 255:red, 0; green, 0; blue, 0 }  ][fill={rgb, 255:red, 0; green, 0; blue, 0 }  ][line width=0.75]      (0, 0) circle [x radius= 3.02, y radius= 3.02]   ;
\draw    (415,161) -- (445,161) ;
\draw [shift={(445,161)}, rotate = 0] [color={rgb, 255:red, 0; green, 0; blue, 0 }  ][fill={rgb, 255:red, 0; green, 0; blue, 0 }  ][line width=0.75]      (0, 0) circle [x radius= 3.02, y radius= 3.02]   ;
\draw [shift={(415,161)}, rotate = 0] [color={rgb, 255:red, 0; green, 0; blue, 0 }  ][fill={rgb, 255:red, 0; green, 0; blue, 0 }  ][line width=0.75]      (0, 0) circle [x radius= 3.02, y radius= 3.02]   ;
\draw    (485,129) -- (517,129) ;
\draw [shift={(517,129)}, rotate = 0] [color={rgb, 255:red, 0; green, 0; blue, 0 }  ][fill={rgb, 255:red, 0; green, 0; blue, 0 }  ][line width=0.75]      (0, 0) circle [x radius= 3.02, y radius= 3.02]   ;
\draw  [dash pattern={on 0.84pt off 2.51pt}]  (517,129) -- (549,129) ;
\draw [shift={(549,129)}, rotate = 0] [color={rgb, 255:red, 0; green, 0; blue, 0 }  ][fill={rgb, 255:red, 0; green, 0; blue, 0 }  ][line width=0.75]      (0, 0) circle [x radius= 3.02, y radius= 3.02]   ;
\draw    (549,129) -- (581,129) ;
\draw [shift={(581,129)}, rotate = 0] [color={rgb, 255:red, 0; green, 0; blue, 0 }  ][fill={rgb, 255:red, 0; green, 0; blue, 0 }  ][line width=0.75]      (0, 0) circle [x radius= 3.02, y radius= 3.02]   ;
\draw  [dash pattern={on 0.84pt off 2.51pt}]  (389,129) -- (421,129) ;
\draw [shift={(421,129)}, rotate = 0] [color={rgb, 255:red, 0; green, 0; blue, 0 }  ][fill={rgb, 255:red, 0; green, 0; blue, 0 }  ][line width=0.75]      (0, 0) circle [x radius= 3.02, y radius= 3.02]   ;
\draw    (421,129) -- (448,129) ;
\draw [shift={(448,129)}, rotate = 0] [color={rgb, 255:red, 0; green, 0; blue, 0 }  ][fill={rgb, 255:red, 0; green, 0; blue, 0 }  ][line width=0.75]      (0, 0) circle [x radius= 3.02, y radius= 3.02]   ;

\draw (71,113.4) node [anchor=north west][inner sep=0.75pt]  [font=\small]  {$z$};
\draw (166,84.4) node [anchor=north west][inner sep=0.75pt]  [font=\small]  {$v$};
\draw (181,111.4) node [anchor=north west][inner sep=0.75pt]  [font=\small]  {$q$};
\draw (272,111.4) node [anchor=north west][inner sep=0.75pt]  [font=\small]  {$x_{i}$};
\draw (347,111.4) node [anchor=north west][inner sep=0.75pt]  [font=\small]  {$z$};
\draw (470,82.4) node [anchor=north west][inner sep=0.75pt]  [font=\small]  {$v$};
\draw (485,109.4) node [anchor=north west][inner sep=0.75pt]  [font=\small]  {$q$};
\draw (580,110.4) node [anchor=north west][inner sep=0.75pt]  [font=\small]  {$x_{i}$};
\draw (439,110.4) node [anchor=north west][inner sep=0.75pt]  [font=\small]  {$p$};
\draw (443,142.4) node [anchor=north west][inner sep=0.75pt]  [font=\small]  {$x_{j}$};
\draw (164,186) node [anchor=north west][inner sep=0.75pt]  [font=\small] [align=left] {(a)};
\draw (455,185) node [anchor=north west][inner sep=0.75pt]  [font=\small] [align=left] {(b)};
\draw (64,222) node [anchor=north west][inner sep=0.75pt]  [font=\small] [align=left] {Figure 2: Two replacement operations for changing the common initial vertex from $\displaystyle z$ to $\displaystyle v$. \ };

\end{tikzpicture}
\end{center}

Since $X\subseteq \Gamma$, every $v\in A\setminus X=Y$ can be viewed as a new common initial vertex. We introduce the following two path replacement operations, as illustrated in Figure 2. 
\textbf{Operation (a)}:
If $N_i\ne \emptyset$, let $q$ be the last vertex of $N_i$ on $P_i$, directed from $z$ to $x_i$. Replace $P_i$ by $vq\cup P_i[q,x_i]$, as illustrated in Figure 2(a). The change in length is at most $1-|N_i|$. \textbf{Operation (b)}:
If $N_j=\emptyset$ and $|N_i|\ge 2$, let $p,q$ be the first and last vertices of $N_i$ on $P_i$, directed from $z$ to $x_i$. Replace $P_i$ by $vq\cup P_i[q,x_i]$ and replace $P_j$ by a $(v,x_j)$-path obtained from $vp\cup P_i[p,z]\cup P_j$, as illustrated in Figure 2(b). The total length changes by at most $2-|E(P_i[p,q])|= 3-|N_i|$. 
Both operations do not change the terminal vertices, and the resulting paths remain pairwise edge-disjoint.
    
We shall prove the desired upper bound of $d_G(v, \Gamma)$. By the minimality of $\ell$, after changing the common initial vertex from $z$ to  $v$ through the preceding operations, the total length of the paths can not be decreased. We divide the discussion into two cases. 

\vspace{0.1cm}
\noindent \textbf{Case 1.} $vz\notin E(G)$. 

In this case, we have $d_G(v,\Gamma)=|N|$, $t=n_0+n_1+n_2+n_3$ and $|N|=n_1+2_2+3n_3$.

\noindent \textbf{Subcase 1.1.} $n_3\ge n_0$.

First, pair each path $P_i$ with $|N_i|=0$ with a distinct path $P_j$ satisfying $|N_j|=3$, and apply operation (b) to each pair. Then, apply operation (a) to all remaining paths. The total length decreases whenever $n_2>0$ or $n_3>n_0$. Consequently, $n_2=0$ and $n_3=n_0$. Hence, 
$$
d_G(v,\Gamma)=|N|=n_1+3n_3=(n_0+n_1+n_3)+n_3=t+n_3\le t+1\le \frac{4t+1}{3},
$$
where the last inequality holds since $t\ge 2$.

\noindent \textbf{Subcase 1.2.} $n_3< n_0$.

First, pair each path $P_i$ with $|N_i|=3$ with a distinct path $P_j$ satisfying $|N_j|=0$, and apply operation (b) to each pair. 
Set $h=n_0-n_3$. There remain exactly $h$ paths $P_j$ with $|N_j|=0$.
If $n_2\ge h$, then pair each of them with a distinct path $P_i$ with $|N_i|=2$, and apply operation (b). Apply operation (a) to every remaining path. Let $\Delta \ell$ denote the change in the total length. We have $0\le \Delta \ell \le h-(n_2-h)=2h-n_2$, which implies $n_2\le 2h=2(n_0-n_3)$. It follows that
$$
\begin{aligned}
3|N|-4t&=3(n_1+2n_2+3n_3)-4(n_0+n_1+n_2+n_3)\\
&=2n_2-4n_0-n_1+5n_3\\
&=2n_2-4h+n_3-n_1\\
&\le n_3-n_1\\
&\le 1.
\end{aligned}
$$
Therefore, $3d_G(v, \Gamma)=3|N|\le 4t+1$.
If $n_2\le h-1$, direct counting yields that
$$
3|N|-4t=2n_2-4h+n_3-n_1\le 2(h-1)-4h+1=-2h-1\le -3.
$$
Therefore, $3d_G(v, \Gamma)=3|N|\le 4t-3<4t+1$.

\vspace{0.1cm}
\noindent \textbf{Case 2.} $vz\in E(G)$.

In this case, since every path contains $z$, and each path contains at most three neighbors of $v$, we have $n_3=0$. Moreover, we have $d_G(v,\Gamma)=|N|+1$, $t=n_0+n_1+n_2$ and $|N|=n_1+2n_2$.

\noindent \textbf{Subcase 2.1.} $n_0=0$.

Apply operation (a) to every path. If $n_2>0$, the total length strictly decreases, contradicting the minimality of $\ell$. Thus $n_2=0$. Since $n_0=n_2=n_3=0$, we obtain $|N|=n_1=t$, and hence
$d_G(v,\Gamma)=t+1\le \frac{4t+1}{3}$. 

\noindent \textbf{Subcase 2.2.} $n_0\ge 1$.

First, choose one path $P_j$ with $|N_j|=0$, and add the edge $vz$ to $P_j$, obtaining a $(v,x_j)$-path. This increases the total length by one. There remain exactly $n_0-1$ paths $P_j$ with $|N_j|=0$. If $n_2\ge n_0-1$, pair each of them with a distinct path $P_i$ with $|N_i|=2$, and apply operation (b). Apply operation (a) to every remaining path. Let $\Delta \ell$ denote the change in the total length. We have $0\le \Delta \ell \le 1+(n_0-1)-[n_2-(n_0-1)]=2n_0-1-n_2$, which implies $n_2\le 2n_0-1$. It follows that
$$
\begin{aligned}
3(|N|+1)-4t&=3(n_1+2n_2+1)-4(n_0+n_1+n_2)\\
&=2n_2-4n_0-n_1+3\\
&\le 2(2n_0-1)-4n_0-n_1+3\\
&= 1-n_1\\
&\le 1.
\end{aligned}
$$
Therefore, $3d_G(v, \Gamma)\le 4t+1$. 
If $n_2\le n_0-2$, direct counting yields that
$$
\begin{aligned}
3(|N|+1)-4t&=2n_2-4n_0-n_1+3\\
&\le2(n_0-2)-4n_0-n_1+3\\
&= -2n_0-n_1-1\\
&\le -5.
\end{aligned}
$$
Therefore, $3d_G(v, \Gamma)\le 4t-5<4t+1$.

Combining Cases 1 and 2, we conclude that $3d_G(v,\Gamma)\le 4t+1$. Since $d_G(v,\Gamma)$ is an integer, $d_G(v,\Gamma)\le \lfloor\frac{4t+1}{3}\rfloor$.
\end{proof}

\begin{proof}[Proof of Theorem~\ref{mainthm}]
Suppose, to the contrary, that $\lambda(G-V(T'))<k$ for any $T'\cong T$ in $G$.
Choose a tree $T_0\cong T$ and a subset $S\subseteq V(T_0)$ with minimum cardinality such that $\lambda(G-S)<k$. Let $(A,B)$ be a partition of $V(G)\setminus S$ satisfying $A,B \neq \emptyset$ and $d_G(A,B)=\lambda(G-S)$. Among all such sets $S$ and $A$, choose a pair $(S,A)$ minimizing $|S|+|A|$.
For our choice, set $B=V(G)\setminus (A\cup S)$, $s=|S|\le m$ and $t=d_G(A,B)=\lambda(G-S)\le k-1$. 

Let $X=\{x\in A: d_G(x,B)>0\}$ and $Y=A\setminus X$. Since $d_G(A,B)=t$, we have $|X|\le t$. We assert that $|A|\ge \delta(G)-s+1$. Otherwise, assume $1\le |A|\le \delta(G)-s$. For any $u\in A$, we have $d_G(u,B)\ge \delta(G)-s-(|A|-1)=\delta(G)-s+1-|A|$. Hence,
$$
\begin{aligned}
t =\sum_{u\in A}d_G(x,B)&\ge |A|(\delta(G)-s+1-|A|)\\
& =\delta(G)-s+(|A|-1)(\delta(G)-s-|A|)\\
& \ge \delta(G)-s\\
&\ge k,
\end{aligned}
$$
contrary to $t\le k-1$. Consequently, $|A|\ge \delta(G)-s+1$. Thus, $|Y|=|A|-|X|\ge \delta(G)-s+1-t\ge 2$.
We now find another copy of $T$ in $Y$. If $t\le 1$, then for any $y\in Y$,
$$
d_{G[Y]}\ge \delta(G)-s-|X|\ge \lfloor\frac{4k}{3}\rfloor+m-3\ge m-1,
$$
so $G[Y]$ contains a tree $T_1\cong T$. Assume $t\ge 2$. By Lemma~\ref{lem1}, we obtain $t$ pairwise edge-disjoint paths $P_1, \ldots, P_t$ with common initial vertex $z\in Y$. Let $\Gamma=\bigcup_{i=1}^tV(P_i)$. As $z\in Y$, we have
$$
d_G(z,A)\ge \delta(G)-s\ge k>t= d_G(z,\Gamma), 
$$
so $A\setminus \Gamma\ne \emptyset$. For any $v\in A\setminus \Gamma$, we know that $v\in Y$ since $X\subseteq \Gamma$. Hence,
$$
d_{G[A\setminus \Gamma]}(v)\ge \delta(G)-s-d_G(v,\Gamma)\ge \lfloor \frac{4k}{3}\rfloor +2m-2-\lfloor \frac{4t+1}{3}\rfloor = m-1.
$$
Thus, there exists a tree $T_1\cong T$ in $G[A\setminus \Gamma]$.

In both cases, let $W=V(T_1)$. Then $W\subseteq Y$, $d_G(W,B)=0$ and $W\cap \Gamma =\emptyset$ when $t\ge 2$. Choose a subset $R\subseteq W$ with minimum cardinality such that $g=\lambda(G-R)<k$.
Let $(C_1, C_2)$ be a partition of $V(G)\setminus R$ satisfying $C_1, C_2\neq \emptyset$ and $d_G(C_1,C_1)=\lambda(G-R)$. Put
$$
P=A\cap C_1, \quad Q=A\cap C_2, \quad S_i=S\cap C_i, \quad B_i=B\cap C_i, (i=1,2),
$$
as illustrated in Figure 3.
Since $R\subseteq W\subseteq Y$, $d_G(R, B)=0$.

\vspace{0.1cm}
\begin{center}

\tikzset{every picture/.style={line width=0.75pt}} 

\begin{tikzpicture}[x=0.75pt,y=0.75pt,yscale=-1,xscale=1]

\draw   (194,60) -- (401,60) -- (401,219) -- (194,219) -- cycle ;
\draw    (265,59) -- (266,218) ;
\draw    (325,59) -- (326,218) ;
\draw  [dash pattern={on 4.5pt off 4.5pt}]  (152,141) -- (427,140) ;

\draw (214,40.4) node [anchor=north west][inner sep=0.75pt]  [font=\small]  {$A\setminus R$};
\draw (292,41.4) node [anchor=north west][inner sep=0.75pt]  [font=\small]  {$S$};
\draw (356,41.4) node [anchor=north west][inner sep=0.75pt]  [font=\small]  {$B$};
\draw (166,98.4) node [anchor=north west][inner sep=0.75pt]  [font=\small]  {$C_{1}$};
\draw (166,170.4) node [anchor=north west][inner sep=0.75pt]  [font=\small]  {$C_{2}$};
\draw (223,92.4) node [anchor=north west][inner sep=0.75pt]  [font=\small]  {$P$};
\draw (223,171.4) node [anchor=north west][inner sep=0.75pt]  [font=\small]  {$Q$};
\draw (291,93.4) node [anchor=north west][inner sep=0.75pt]  [font=\small]  {$S_{1}$};
\draw (288,173.4) node [anchor=north west][inner sep=0.75pt]  [font=\small]  {$S_{2}$};
\draw (358,93.4) node [anchor=north west][inner sep=0.75pt]  [font=\small]  {$B_{1}$};
\draw (356,172.4) node [anchor=north west][inner sep=0.75pt]  [font=\small]  {$B_{2}$};
\draw (146,243) node [anchor=north west][inner sep=0.75pt]  [font=\small] [align=left] {Figure 3: Illustration for the proof of Theorem 1.5.};

\end{tikzpicture}
\end{center}

\vspace{0.1cm}
\noindent \textbf{Claim 1.}
    $S_1, S_2, B_1, B_2\neq \emptyset$.

\vspace{0.1cm}
\noindent \textbf{Proof of Claim 1.} We use the method similar to that in the proof of Theorem~\ref{mainthm1}. Suppose first that $S\subseteq C_2$. If $P=\emptyset$, then $C_1=B_1\subseteq B$, and hence $g=d_{G-R}(C_1)=d_G(C_1)\ge k$, a contradiction. Thus, $P\ne \emptyset$. If $B_2=\emptyset$, then
$$
|R|+|C_2|=|R|+|Q|+|S|=|A|-|P|+|S|<|A|+|S|, 
$$
contradicting the choice of $(S,A)$. Hence $B_2\ne \emptyset$. 
Since $d_G(R,B)=0$, counting the edges across the two edge-cuts gives
$$
t+g-d_{G-R}(P)-d_{G-S}(B_2)=2d_G(Q,B_1)+d_G(B_1,S)\ge 0.
$$
As $P\subsetneq G-R$ and $B_2\subsetneq G-S$, we get $d_{G-R}(P)\ge g$ and $d_{G-S}(B_2)\ge t$. So
$$
t+g\ge d_{G-R}(P)+d_{G-S}(B_2)\ge g+t.
$$
Thus $d_{G-R}(P)=g$. However, 
$$
|R|+|P|\le |A|<|A|+|S|,
$$
a contradiction to the minimality of $|S|+|A|$.
Therefore $S_1, S_2\ne \emptyset$.

We next show $B_1, B_2\ne \emptyset$. If $B_1=\emptyset$, then $C_1=P\cup S_1$ and 
$$
|R|+|C_1|=|R|+|P|+|S_1|\le |A|+|S_1|<|A|+|S|, 
$$
again a contradiction. Hence $B_1\ne \emptyset$. Symmetrically, $B_2\ne \emptyset$. This proves the claim.

By Claim 1, we have $S_i\subsetneq S$ and $B_i\subsetneq G-S_i$ for $i=1,2$, so we get $\lambda(G-S_1)\ge k$ and $\lambda(G-S_2)\ge k$. Since $d_G(R,B)=0$, we have
$$
d_{G-S_1}(B_1)=d_G(B_1,P)+d_G(B_1,Q)+d_G(B_1,S_2)+d_G(B_1, B_2).
$$
On the other hand, 
$$
g\ge d_G(B_1, Q)+d_G(B_1, S_2)+d_G(B_1, B_2)+d_G(P,Q).
$$
It follows that 
$$
k-1\ge g\ge d_{G-S_1}(B_1)-d_G(B_1,P)+d_G(P,Q)\ge k-d_G(B_1,P)+d_G(P,Q),
$$
and hence $d_G(B_1,P)\ge d_G(P,Q)+1$. Symmetrically, $d_G(B_2,Q)\ge d_G(P,Q)+1$.
Consequently, 
$$
t\ge d_G(B_1,P)+d_G(B_2,Q)\ge 2d_G(P,Q)+2\ge 2. 
$$
Thus, the paths $P_1,\ldots,P_t$ from Lemma~\ref{lem1} are available. Because $R\subseteq W$ and $W\cap \Gamma=\emptyset$, all the paths $P_i$ are in $G[A\setminus R]$ and the common initial vertex $z$ lies in $P$ or $Q$. If $z\in Q$, each edge $x_iy_i$ with $x_i\in P$ and $y_i\in B_1$ corresponds to an edge-disjoint path $P_i$ from $Q$ to $P$, which must use an edge between $P$ and $Q$. Therefore, $d_G(P,Q)\ge d_G(B_1,P)$, a contradiction to $d_G(B_1,P)\ge d_G(P,Q)+1$. If $z\in P$, we can similarly get a contradiction to $d_G(B_2,Q)\ge d_G(P,Q)+1$. This completes the proof.

\end{proof}

\section{Concluding Remarks}\label{sec4}

The proofs in this paper employ two different approaches: a reduction argument involving induced subgraphs for adjacent vertices and an extremal system of edge-disjoint paths for arbitrary trees. Although our minimum degree bound for arbitrary trees is linear in both $k$ and $m$, a gap remains between this bound and the bound conjectured by Hasunuma. 
It would be interesting to determine whether the conjectured minimum degree condition can be achieved for arbitrary trees, or at least for special classes of trees such as paths and so on.

\section*{Declaration of competing interest}
 The authors declare that they have no known competing financial interests or personal relationships that could have appeared to influence the work reported in this paper.

\end{document}